\documentclass[12pt]{amsart}
\usepackage[letterpaper]{geometry}
\usepackage{amssymb}

\newtheorem{thm}{\bf Theorem}[section]
\newtheorem{lemma}[thm]{\bf Lemma}

\theoremstyle{definition}
\newtheorem*{defi}{\bf Definition}

\begin{document}

\title[Influence and Pseudorandomness of Boolean Functions]{Influence and Pseudorandomness of Boolean Functions with Respect to Linear Equations}

\author[Norbert Hegyv\'ari]{Norbert Hegyv\'ari}
\address{Norbert Hegyv\'ari, ELTE TTK, E\"otv\"os University, Institute of Mathematics, H-1117 P\'azm\'any st.\ 1/c, Budapest, Hungary and Alfr\'ed R\'enyi Institute of Mathematics, Hungarian Academy of Sciences, H-1364 Budapest, P.O.Box 127.}
\email{hegyvari@renyi.hu}

\begin{abstract}
The influence of a Boolean function measures its sensitivity to changes in individual coordinates and plays a central role in the study of Boolean functions. In this paper, we establish connections between total influence and the number of solutions to homogeneous linear equations in the support of Boolean functions on $\mathbb{F}_q^n$. Our results show that low total influence imposes a pseudorandom structure on the support with respect to any fixed homogeneous linear equation in $r \ge 3$ variables with nonzero coefficients. We investigate this phenomenon both for cap sets in $\mathbb{F}_3^n$ and for general linear forms over finite fields.
\bigskip


\end{abstract}

\maketitle

\section{Introduction}

The study of the influence of variables on Boolean functions via Fourier analysis dates back to the seminal work of Kahn, Kalai, and Linial \cite{KKL88}. Additive-combinatorial methods have found applications
in several areas of theoretical computer science,
including property testing, coding theory, randomness
extraction, and pseudorandomness; see, e.g.,
\cite{Lovett17}.

In \cite{H1}, we investigated a connection between the total influence of a Boolean function, its support, and the support of its Fourier transform. More precisely, for a Boolean function $f : \mathbb{F}_2^n \to \{0,1\}$ with support $A = f^{-1}(1)$, we obtained the inequality
\[
\frac{|A|^3}{64E(A)} < I(f)|\operatorname{supp}(\widehat{f})|,
\]
where $E(A)$ is the additive energy of $A$ (see, e.g., \cite{TV06}), defined as the number of quadruples $(a_1,a_2,a_3,a_4) \in A^4$ satisfying $a_1+a_2=a_3+a_4$; formally,
\[
E(A) := |\{(a_1,a_2,a_3,a_4) \in A^4 : a_1+a_2=a_3+a_4\}|.
\]
Equivalently, the additive energy can be viewed as the number of solutions in $A^4$ to the linear equation $a_1+a_2-a_3-a_4=0$.

In the spirit of extending influence bounds from the Boolean cube to general product spaces \cite{BKKKL92}, it is natural to generalize this relationship by replacing $\mathbb{F}_2^n$ with $\mathbb{F}_q^n$, and by replacing the additive energy equation with an arbitrary homogeneous linear equation $L(x_1,\ldots,x_r) = \beta_1x_1+\cdots+\beta_rx_r = 0$.

The aim of this note is to establish a link between the number of solutions to this equation in $A^r$ and the generalized influence of a Boolean function. In Section~\ref{sec:capsets}, we concentrate on cap sets in $\mathbb{F}_3^n$ (see \cite{EG17} for the celebrated upper bound on their size), while in Section~\ref{sec:general}, we address general linear forms with $r \ge 3$ variables using Fourier-analytic product estimates in the spirit of \cite{S}. In particular, we show that small total influence of the indicator function of $A$ forces $A$ to behave pseudorandomly with respect to the prescribed linear equation $L$.

The paper is organized as follows. In Section~\ref{sec:notation}, we introduce the notation used throughout the paper. Section~\ref{sec:preliminaries} contains the Fourier-analytic preliminaries, including a formula expressing the total influence in terms of the Fourier coefficients.

In Section~\ref{sec:capsets}, we prove the influence
bound for cap sets in $\mathbb{F}_3^n$. Section~\ref{sec:general}
establishes the general result for homogeneous linear forms.
Finally, we discuss a geometric interpretation of the
total influence in terms of the edge boundary in the
$q$-ary Hamming graph, and derive a corresponding
geometric formulation of our main result.

\medskip

\section{Notation}\label{sec:notation}

Throughout the paper, $q$ denotes a prime and $n \geq 1$ is the dimension. We denote the $j$-th standard basis vector of $\mathbb{F}_q^n$ by $e_j$. For $x,\xi \in \mathbb{F}_q^n$, we use the standard inner product $\langle \xi,x\rangle = \sum_{j=1}^n \xi_j x_j$.

For $t \in \mathbb{F}_q$ (identified with a representative in $\{0,1,\ldots,q-1\}$), let $e_q(t) = e^{2\pi i t/q}$ denote the corresponding additive character.

For a subset $A \subseteq \mathbb{F}_q^n$, $\mathbf{1}_A : \mathbb{F}_q^n \to \{0,1\}$ denotes its indicator function. Given a Boolean function $f : \mathbb{F}_q^n \to \{0,1\}$, we write $A = f^{-1}(1)$ for its support and
\[
\alpha = \frac{|A|}{q^n} = \mathbb{E}_{x\in\mathbb{F}_q^n}[f(x)]
\]
for its density.

Let $r \geq 2$, and consider a homogeneous linear equation
\[
L(x_1,\ldots,x_r) = \beta_1x_1+\cdots+\beta_rx_r = 0,
\]
where $\beta_j \in \mathbb{F}_q^*$ and $x_j \in \mathbb{F}_q^n$. For a subset $A \subseteq \mathbb{F}_q^n$, we denote by
\[
N_L(A) = \left|\left\{(x_1,\ldots,x_r) \in A^r : \sum_{j=1}^r \beta_j x_j = 0\right\}\right|
\]
the number of solutions of this equation in $A^r$. We also use the normalized solution count
\[
\Lambda_L(A) = \frac{N_L(A)}{q^{n(r-1)}}.
\]

Throughout the paper, $x$ is understood to be uniformly
distributed over $\mathbb F_q^n$. We write
$\mathbb P_x$ and $\mathbb E_x$ for the corresponding
probability and expectation, respectively. In particular,
for a function $g:\mathbb F_q^n\to\mathbb C$, we have
\[
\mathbb E_x g(x)
=\mathbb E_{x\in\mathbb F_q^n}g(x)
=\frac{1}{q^n}\sum_{x\in\mathbb F_q^n}g(x).
\]
For $\xi=(\xi_1,\ldots,\xi_n)\in\mathbb F_q^n$,
we denote its weight by $\operatorname{wt}(\xi)=|\{j\in\{1,\ldots,n\}:\xi_j\neq 0\}|$.

\section{Preliminaries}\label{sec:preliminaries}

For a function $g : \mathbb{F}_q^n \to \mathbb{C}$, we use the normalized Fourier transform
\[
\widehat{g}(\xi) = \mathbb{E}_{x\in\mathbb{F}_q^n} g(x) e_q(-\langle \xi, x \rangle), \qquad \xi \in \mathbb{F}_q^n.
\]
By the orthogonality of characters, we have the Fourier inversion formula
\[
g(x) = \sum_{\xi\in\mathbb{F}_q^n} \widehat{g}(\xi) e_q(\langle \xi, x \rangle), \qquad x \in \mathbb{F}_q^n,
\]
as well as Parseval's identity
\[
\mathbb{E}_{x\in\mathbb{F}_q^n} |g(x)|^2 = \sum_{\xi\in\mathbb{F}_q^n} |\widehat{g}(\xi)|^2.
\]

\begin{defi}[Influence in the vector space $\mathbb{F}_q^n$]
For a Boolean function $f : \mathbb{F}_q^n \to \{0,1\}$, $j \in \{1,\ldots,n\}$, and $d \in \mathbb{F}_q \setminus \{0\}$, the $d$-direction influence of $f$ along coordinate $j$ is
\[
\mathrm{Inf}_{j,d}(f) = \mathbb{P}_x[f(x) \neq f(x + d \cdot e_j)],
\]
and the $j$-th coordinate influence is
\[
\mathrm{Inf}_j(f) = \frac{1}{q-1} \sum_{d \neq 0} \mathrm{Inf}_{j,d}(f).
\]
The total influence is $I(f) = \sum_{j=1}^n \mathrm{Inf}_j(f)$. Note that since $f$ takes values in $\{0,1\}$, we have
\[
\mathrm{Inf}_{j,d}(f) = \mathbb{E}_x\bigl[|f(x + d \cdot e_j) - f(x)|^2\bigr].
\]
\end{defi}

In the following lemma, we derive a general formula expressing the influence of a Boolean function in terms of its Fourier coefficients (see, e.g., \cite{H1} for the binary case).

\begin{lemma}\label{lem:influence}
For any function $f : \mathbb{F}_q^n \to \{0,1\}$,
\[
\mathrm{Inf}_{j,d}(f) = \sum_{\xi\in\mathbb{F}_q^n} |\widehat{f}(\xi)|^2 \cdot |e_q(d \cdot \xi_j) - 1|^2,
\qquad
\mathrm{Inf}_j(f) = \frac{2q}{q-1} \sum_{\xi : \xi_j \neq 0} |\widehat{f}(\xi)|^2,
\]
and
\[
I(f) = \frac{2q}{q-1} \sum_{\xi\in\mathbb{F}_q^n} \operatorname{wt}(\xi) |\widehat{f}(\xi)|^2.
\]
\end{lemma}

\begin{proof}
By the Fourier inversion formula, and since $\langle \xi, d \cdot e_j \rangle = d \cdot \xi_j$, shifting the argument by $d \cdot e_j$ yields
\[
f(x + d \cdot e_j) - f(x) = \sum_{\xi\in\mathbb{F}_q^n} \widehat{f}(\xi) \bigl(e_q(d \cdot \xi_j) - 1\bigr) e_q(\langle \xi, x \rangle).
\]
Applying Parseval's identity, we obtain
\[
\mathrm{Inf}_{j,d}(f) = \mathbb{E}_x\bigl[|f(x + d \cdot e_j) - f(x)|^2\bigr] = \sum_{\xi\in\mathbb{F}_q^n} |\widehat{f}(\xi)|^2 \cdot |e_q(d \cdot \xi_j) - 1|^2.
\]
Next, note that $|e_q(d \cdot \xi_j) - 1|^2 = 2 - 2\cos(2\pi d \xi_j / q)$, which vanishes when $\xi_j = 0$. When $\xi_j \neq 0$, since $q$ is prime, the product $d \xi_j$ runs through all of $\mathbb{F}_q \setminus \{0\}$ as $d$ varies over $\mathbb{F}_q \setminus \{0\}$. By the orthogonality of characters,
\[
\sum_{d \neq 0} \cos(2\pi d \xi_j / q) = \operatorname{Re}\!\left(\sum_{t\in\mathbb{F}_q} e_q(t) - 1\right) = -1,
\]
and therefore averaging over $d \in \mathbb{F}_q \setminus \{0\}$ for $\xi_j \neq 0$ yields
\[
\frac{1}{q-1} \sum_{d \neq 0} \bigl(2 - 2\cos(2\pi d \xi_j / q)\bigr) = \frac{1}{q-1}\bigl(2(q-1) - 2(-1)\bigr) = \frac{2q}{q-1}.
\]
This gives the desired expression for $\mathrm{Inf}_j(f)$. Furthermore,
\[
I(f) = \sum_{j=1}^n \mathrm{Inf}_j(f) = \frac{2q}{q-1} \sum_{j=1}^n \sum_{\xi\in\mathbb{F}_q^n : \xi_j \neq 0} |\widehat{f}(\xi)|^2 = \frac{2q}{q-1} \sum_{\xi\in\mathbb{F}_q^n} |\widehat{f}(\xi)|^2 \sum_{j : \xi_j \neq 0} 1.
\]
Since the inner sum is precisely $\operatorname{wt}(\xi)$, we obtain
\[
I(f) = \frac{2q}{q-1} \sum_{\xi\in\mathbb{F}_q^n} \operatorname{wt}(\xi) |\widehat{f}(\xi)|^2. \qedhere
\]
\end{proof}

\section{Influence bounds for cap sets in $\mathbb{F}_3^n$}\label{sec:capsets}

In the following theorem, we specialize to the equation $x+y+z=0$ over $\mathbb{F}_3^n$. Recall that a subset $A \subseteq \mathbb{F}_3^n$ is called a \emph{cap set} if the equation
\[
x+y+z=0, \qquad x,y,z \in A,
\]
has only trivial solutions. Denote by $E_3(A)$ the number of solutions of
\[
a_1+a_2+a_3 = b_1+b_2+b_3, \qquad a_i,b_i \in A.
\]

\begin{thm}\label{thm:capset}
Let $A \subseteq \mathbb{F}_3^n$ be a nonempty cap set. Let $f = \mathbf{1}_A$, $\alpha = |A|/3^n$, and $S = \operatorname{supp}(\widehat{f})$. Then
\[
I(f)(|S|-1)
\geq 3\frac{\alpha^3(1-\alpha)|\alpha^2 - 3^{-n}|^2}{3^{-5n}E_3(A) - \alpha^6}
\geq 3\frac{\alpha^2|\alpha^2 - 3^{-n}|^3}{3^{-5n}E_3(A) - \alpha^6}.
\]
\end{thm}

\begin{proof}
First observe that $A \subsetneq \mathbb{F}_3^n$.  Because $A$ is nonempty, it follows that $\alpha \in (0,1)$, and hence $0 \in S$ (as $\widehat{f}(0) = \alpha > 0$) so that $|S \setminus \{0\}| = |S| - 1$. By Parseval's identity,
\[
\sum_{\xi \neq 0} |\widehat{f}(\xi)|^2 = \mathbb{E}_x[|f(x)|^2] - |\widehat{f}(0)|^2 = \alpha(1-\alpha) > 0,
\]
which implies that there exists $\xi \neq 0$ with $\widehat{f}(\xi) \neq 0$. Consequently, $|S| - 1 \geq 1$ and
\[
M_6(f) := \sum_{\xi \neq 0} |\widehat{f}(\xi)|^6 > 0.
\]

By Lemma~\ref{lem:influence} (with $q=3$), since $\operatorname{wt}(0) = 0$ and $\operatorname{wt}(\xi) \geq 1$ for every $\xi \neq 0$, we obtain
\begin{equation}\label{eq:poincare}
I(f) = 3\sum_{\xi\in\mathbb{F}_3^n} \operatorname{wt}(\xi)|\widehat{f}(\xi)|^2
\geq 3\sum_{\xi \neq 0} |\widehat{f}(\xi)|^2
= 3\alpha(1-\alpha).
\end{equation}

Next, since $A$ is a cap set, the equation $x+y+z=0$ has exactly $|A|$ solutions in $A^3$. By the orthogonality of characters,
\[
\sum_{\xi\in\mathbb{F}_3^n} \widehat{f}(\xi)^3
= \frac{1}{3^{3n}} \sum_{x,y,z \in A} \sum_{\xi\in\mathbb{F}_3^n} e_3\bigl(-\langle \xi, x+y+z \rangle\bigr)
= \frac{|A|}{3^{2n}}
= \alpha 3^{-n}.
\]
Since $\widehat{f}(0) = \alpha$, it follows that $\sum_{\xi \neq 0} \widehat{f}(\xi)^3 = \alpha 3^{-n} - \alpha^3$, and therefore
\begin{equation}\label{eq:cap-fourier}
\alpha|\alpha^2 - 3^{-n}| = \left|\sum_{\xi \neq 0} \widehat{f}(\xi)^3\right|.
\end{equation}

Applying the triangle inequality and the Cauchy--Schwarz inequality to \eqref{eq:cap-fourier} directly yields
\[
\alpha|\alpha^2-3^{-n}|
\leq
\sum_{\xi\in S\setminus\{0\}}|\widehat f(\xi)|^3
\leq
\sqrt{|S|-1}\,
\sqrt{\sum_{\xi\in S\setminus\{0\}}|\widehat f(\xi)|^6}
=
\sqrt{(|S|-1)M_6(f)}.
\]
Squaring both sides and dividing by $M_6(f) > 0$, we obtain
\begin{equation}\label{eq:cs-support}
|S| - 1 \geq \frac{\alpha^2|\alpha^2 - 3^{-n}|^2}{M_6(f)}.
\end{equation}
Multiplying \eqref{eq:poincare} and \eqref{eq:cs-support} gives
\begin{equation}\label{eq:cap-sharp}
I(f)(|S|-1) \geq 3\frac{\alpha^3(1-\alpha)|\alpha^2 - 3^{-n}|^2}{M_6(f)}.
\end{equation}

To deduce the second inequality, note that since $f$ is an indicator function, we have $|\widehat{f}(\xi)| \leq \mathbb{E}_x[f(x)] = \alpha$ for every $\xi \in \mathbb{F}_3^n$. Hence, by \eqref{eq:cap-fourier} and Parseval's identity,
\[
\alpha|\alpha^2 - 3^{-n}|
= \left|\sum_{\xi \neq 0} \widehat{f}(\xi)^3\right|
\leq \sum_{\xi \neq 0} |\widehat{f}(\xi)|^3
\leq \alpha \sum_{\xi \neq 0} |\widehat{f}(\xi)|^2
= \alpha^2(1-\alpha).
\]
Dividing by $\alpha > 0$ gives $\alpha(1-\alpha) \geq |\alpha^2 - 3^{-n}|$, which together with \eqref{eq:cap-sharp} implies
\[
I(f)(|S|-1) \geq 3\frac{\alpha^2|\alpha^2 - 3^{-n}|^3}{M_6(f)}.
\]

Finally, to express $M_6(f)$ in terms of $E_3(A)$, the orthogonality of characters yields
\begin{align*}
\sum_{\xi\in\mathbb{F}_3^n} |\widehat{f}(\xi)|^6
&= \sum_{\xi\in\mathbb{F}_3^n} \widehat{f}(\xi)^3 \overline{\widehat{f}(\xi)}^3 \\
&= \frac{1}{3^{6n}} \sum_{a_1,a_2,a_3,b_1,b_2,b_3 \in A} \sum_{\xi\in\mathbb{F}_3^n} e_3\bigl(\langle \xi, b_1+b_2+b_3-a_1-a_2-a_3 \rangle\bigr) \\
&= 3^{-5n} E_3(A).
\end{align*}
Since $\widehat{f}(0) = \alpha$, we have $M_6(f) = 3^{-5n}E_3(A) - \alpha^6 > 0$. Substituting this identity into the two inequalities above completes the proof.
\end{proof}

\section{Influence bounds for general linear forms}\label{sec:general}

\begin{thm}\label{thm:general}
Let $f : \mathbb{F}_q^n \to \{0,1\}$ be a Boolean function with support $A$ and density $\alpha \in (0,1)$. Let
\[
L(x_1,\ldots,x_r) = \beta_1x_1+\cdots+\beta_rx_r,
\]
where $\beta_j \in \mathbb{F}_q^*$ for every $j$ and $r \geq 3$. Then
\[
I(f) \geq \frac{2q}{q-1}\left(\frac{|\Lambda_L(A) - \alpha^r|}{\alpha(1-\alpha)}\right)^{\frac{2}{r-2}}.
\]
\end{thm}

\begin{proof}
By the orthogonality of characters, we have
\[
\sum_{\xi\in\mathbb{F}_q^n} \prod_{j=1}^r \widehat{f}(\beta_j\xi)
= \frac{1}{q^{rn}} \sum_{x_1,\ldots,x_r \in A} \sum_{\xi\in\mathbb{F}_q^n} e_q\!\left(-\left\langle \xi, \sum_{j=1}^r \beta_j x_j \right\rangle\right)
= \frac{N_L(A)}{q^{n(r-1)}} = \Lambda_L(A).
\]
Since $\widehat{f}(0) = \alpha$, it follows that
\[
\Lambda_L(A) - \alpha^r = \sum_{\xi \neq 0} \prod_{j=1}^r \widehat{f}(\beta_j\xi).
\]

Put $D = |\Lambda_L(A) - \alpha^r|$ and
\[
P(\xi) = \prod_{j=1}^r |\widehat{f}(\beta_j\xi)|, \qquad \xi \in \mathbb{F}_q^n \setminus \{0\}.
\]
Since $n \geq 1$, the set $\mathbb{F}_q^n \setminus \{0\}$ is finite and nonempty, so $P_0 := \max_{\xi \neq 0} P(\xi)$ is well-defined. By the triangle inequality, $D \leq \sum_{\xi \neq 0} P(\xi)$. Since $P(\xi) \leq P_0$ and $1 - \frac{2}{r} > 0$ (as $r \geq 3$), we obtain
\[
D \leq P_0^{1-\frac{2}{r}} \sum_{\xi \neq 0} \prod_{j=1}^r |\widehat{f}(\beta_j\xi)|^{2/r}.
\]
Applying H\"older's inequality with all $r$ exponents equal to $r$, we get
\[
\sum_{\xi \neq 0} \prod_{j=1}^r |\widehat{f}(\beta_j\xi)|^{2/r} \leq \prod_{j=1}^r \left(\sum_{\xi \neq 0} |\widehat{f}(\beta_j\xi)|^2\right)^{1/r}.
\]
Since every $\beta_j$ is nonzero, multiplication by $\beta_j$ permutes the nonzero elements of $\mathbb{F}_q^n$. Thus, by Parseval's identity (and since $f$ takes values in $\{0,1\}$),
\[
\sum_{\xi \neq 0} |\widehat{f}(\beta_j\xi)|^2 = \sum_{\xi \neq 0} |\widehat{f}(\xi)|^2 = \mathbb{E}_x[|f(x)|^2] - |\widehat{f}(0)|^2 = \alpha(1-\alpha).
\]
Consequently, $D \leq P_0^{1-\frac{2}{r}}\alpha(1-\alpha)$, and since $\alpha \in (0,1)$ and $r \geq 3$, we deduce
\begin{equation}\label{eq:max-product}
P_0 \geq \left(\frac{D}{\alpha(1-\alpha)}\right)^{\frac{r}{r-2}}.
\end{equation}

On the other hand, let $J = \sum_{\xi\in\mathbb{F}_q^n} \operatorname{wt}(\xi)|\widehat{f}(\xi)|^2$. By Lemma~\ref{lem:influence}, $J = \frac{q-1}{2q}I(f)$. Since $\operatorname{wt}(\eta) \geq 1$ for every $\eta \neq 0$, we have $|\widehat{f}(\eta)|^2 \leq J$ for all $\eta \neq 0$. In particular, for every $\xi \neq 0$ (so that $\beta_j\xi \neq 0$ for all $j$), we obtain $P(\xi) \leq J^{r/2}$. Therefore, $P_0 \leq J^{r/2}$. Combining this with \eqref{eq:max-product} yields
\[
J^{r/2} \geq \left(\frac{D}{\alpha(1-\alpha)}\right)^{\frac{r}{r-2}}.
\]
Raising both sides to the power $2/r$ gives
\[
J \geq \left(\frac{D}{\alpha(1-\alpha)}\right)^{\frac{2}{r-2}}.
\]
Recalling that $J = \frac{q-1}{2q}I(f)$ and $D = |\Lambda_L(A) - \alpha^r|$, we finally arrive at
\[
I(f) \geq \frac{2q}{q-1}\left(\frac{|\Lambda_L(A) - \alpha^r|}{\alpha(1-\alpha)}\right)^{\frac{2}{r-2}},
\]
as claimed.
\end{proof}

\section{Concluding remarks}

Theorem~\ref{thm:general} has a natural pseudorandomness
interpretation. It shows that if the total influence of
the indicator function of $A$ is small, then the
normalized number of solutions to the prescribed
linear equation $L$ in $A^r$ is close to the value
$\alpha^r$ determined by the density of $A$.
Thus, small total influence forces $A$ to behave
pseudorandomly with respect to the linear equation $L$.

There is also a natural geometric interpretation of the
total influence. Consider the $q$-ary Hamming graph
$H(n,q)$, whose vertex set is $\mathbb F_q^n$, with two
vertices adjacent whenever they differ in exactly one
coordinate. Let $\partial A$ denote the set of undirected
edges having exactly one endpoint in $A$.

For $j\in\{1,\ldots,n\}$, let $\partial_j A$ denote the
set of boundary edges parallel to the $j$-th coordinate
direction. By the definition of influence, we have
\[
\operatorname{Inf}_j(f)
=
\frac{1}{q^n(q-1)}
\sum_{x\in\mathbb F_q^n}
\sum_{d\in\mathbb F_q^*}
|f(x+de_j)-f(x)|.
\]
Since $f$ is the indicator function of $A$, the inner
absolute difference equals $1$ precisely when the
corresponding pair of vertices forms a boundary edge.
Moreover, each undirected boundary edge parallel to
$e_j$ is counted exactly twice in the above sum.
Consequently, $\operatorname{Inf}_j(f)=
\frac{2|\partial_j A|}{q^n(q-1)}$.
Summing over all coordinate directions, we obtain
\[
I(f)=\frac{2|\partial A|}{q^n(q-1)}.
\]
In particular, the total influence is precisely the
normalized edge boundary of $A$ in the $q$-ary Hamming
graph.

Combining this identity with Theorem~\ref{thm:general},
we obtain the equivalent geometric formulation
\[
|\Lambda_L(A)-\alpha^r|
\leq
\alpha(1-\alpha)
\left(\frac{|\partial A|}{q^{n+1}}\right)^{
\frac{r-2}{2}}.
\]
Thus, a sufficiently small normalized edge boundary
in the $q$-ary Hamming graph forces $A$ to behave
pseudorandomly with respect to the linear equation $L$,
with the required smallness depending on $\alpha$
and $r$.

\vskip1cm

\noindent\textbf{AI use.}
The author conceived the main mathematical ideas and
devised the proof strategies. ChatGPT-6 assisted in
deriving and verifying the formulas, suggested a
simplification of one step in the proof of Theorem 4.1,
and helped improve the English grammar and presentation
of the manuscript. The author takes full responsibility
for the content and has reviewed the final text.

\bigskip
\noindent\textbf{Acknowledgements.} The research is supported by the National Research, Development and Innovation Office NKFIH Grant No.\ K-146387.

\medskip
\noindent\textbf{Data availability.} No data was used for the research described in the article.

\end{document}